\documentclass{article}

\usepackage[top=25.4truemm,bottom=25.4truemm,left=25.4truemm,right=25.4truemm]{geometry}
\usepackage{amsmath,amssymb,amsthm}
\usepackage[all]{xy}
\usepackage{amsxtra}
\usepackage{hyperref}

\newtheorem{theorem}{Theorem}[section]

\newtheorem{lemma}[theorem]{Lemma}
\newtheorem{proposition}[theorem]{Proposition}

\newtheorem{conjecture}[theorem]{Conjecture}

\theoremstyle{definition}

\newcommand{\Proj}{\mathrm{Proj}}
\newcommand{\GL}{\mathrm{GL}}
\newcommand{\PGL}{\mathrm{PGL}}
\newcommand{\SL}{\mathrm{SL}}
\newcommand{\PSL}{\mathrm{PSL}}

\begin{document}

\title{New cases of the unramified Fontaine-Mazur conjecture in dimension three}
\author{Shun Ohkubo\thanks{Kumamoto University, Department of Mathematics, kurokami, Chuo-ku, Kumamoto city, Kumamoto, 860-8555, Japan. E-mail address: shun.ohkubo@gmail.com 2020 Mathematics Subject Classification: Primary 11F80; secondary 12F12. Keywords: Fontaine-Mazur conjecture, Inverse Galois theory.}}
\date{\today}
\maketitle

\begin{abstract}
We prove new cases of the unramified Fontaine-Mazur conjecture in dimensions two and three without assuming that $\rho$ is odd or that $\bar{\rho}$ is geometrically irreducible. More precisely, our result in dimension three asserts that if $\rho:G_{\mathbb{Q},\{2,\infty\}}\to \GL_3(F)$ is a continuous group homomorphism where $G_{\mathbb{Q},\{2,\infty\}}$ is the Galois group of a maximal extension over $\mathbb{Q}$ unramified at all finite places $v\neq 2$ of $\mathbb{Q}$, and $F$ is a local field with a finite residue field of cardinality $q\equiv 3\mod 2^3$, then the image of $\rho$ is a finite $2$-group.
\end{abstract}

\section{Statements of results}

Fontaine and Mazur, in \cite{FM}, propose a series of conjectures concerning $p$-adic representations of Galois groups of number fields. One of the conjectures referred to as the unramified Fontaine-Mazur conjecture is the following \cite[Conjecture 5\rm{a}]{FM}.

\begin{conjecture}
Let $K$ be a number field, $S$ a finite set of places of $K$ containing all infinite places of $K$, $G_{K,S}$ the Galois group of a maximal extension over $K$ unramified at all finite places $v\notin S$, and $p$ a prime not dividing the characteristic of any finite place $v\in S$. Then, for any continuous group homomorphism $\rho:G_{K,S}\to \GL_n(\mathbb{Q}_p)$, $\rho(G_{K,S})$ is finite.
\end{conjecture}

Then, Boston proposes the following strengthening of the unramified Fontaine-Mazur conjecture \cite[Conjecture 2]{Bos}, which can be applied to study deformations of residual representations \cite[Corollary to Conjecture 2]{Bos}.

\begin{conjecture}
Let $K$ be a number field, $S$ a finite set of places of $K$ containing all infinite places of $K$, and $p$ a prime not dividing the characteristic of any finite place $v\in S$. Then, for any continuous group homomorphism $\rho:G_{K,S}\to \GL_n(R)$ where $R$ is a complete noetherian local ring with finite residue field of characteristic $p$, $\rho(G_{K,S})$ is finite.
\end{conjecture}

Both the unramified Fontaine-Mazur conjecture and Boston's strengthening of it remain open at the time of writing. However, they are studied extensively, and many partial results are obtained. For example, the unramified Fontaine-Mazur conjecture is conditionally true upon Fontaine-Mazur conjecture for geometric $p$-adic representations \cite[Conjecture 1]{FM} and Tate conjecture \cite[Remark to Conjecture 5\rm{a}]{FM}, \cite[Proposition 3.2]{KW}; the unramified Fontaine-Mazur conjecture is true when $\rho(G_{K,S})$ is solvable as an abstract group \cite[Lemma 2.1]{KW}; Boston's strengthening of the unramified Fontaine-Mazur conjecture is true when $n=2,K=\mathbb{Q}$, $p$ is odd, and $\rho$ is odd \cite[Theorem 1.2]{Luo}. Although progress are made on the unramified Fontaine-Mazur conjecture and Boston's strengthening of it, verifying either conjecture in full generality remains out of reach at present because of technical difficulties. 

The aim of this paper is to provide further evidence for both the unramified Fontaine-Mazur conjecture and Boston's strengthening of it. More precisely, we prove new cases of Boston's strengthening of the unramified Fontaine-Mazur conjecture in Theorems \ref{Theorem 1}, \ref{Theorem 2}, as well as new cases of the unramified Fontaine-Mazur conjecture in Theorem \ref{Theorem 3}. The latter result also applies to representations with coefficients in local fields of equal characteristic $p$, such as $\mathbb{F}_p((t))$.

\begin{theorem}\label{Theorem 1}
Let $k$ be a finite field of odd characteristic, and $\bar{\rho}:G_{\mathbb{Q},\{2,\infty\}}\to \GL_n(k)$ a group homomorphism. We assume that a $2$-Sylow subgroup of $\Proj(\bar{\rho})(G_{\mathbb{Q},\{2,\infty\}})$ has order less than or equal to $2^4$, and is not cyclic of order $2^4$, where $\Proj(\bar{\rho}):G_{\mathbb{Q},\{2,\infty\}}\to \PGL_n(k)$ denotes the composition of $\bar{\rho}$ followed by the canonical map $\GL_n(k)\to \PGL_n(k)$. Then, for any lift $\rho:G_{\mathbb{Q},\{2,\infty\}}\to \GL_n(R)$ of $\bar{\rho}$ to $R$, where $R$ is a complete noetherian local ring equipped with an isomorphism $R/\mathfrak{m}\to k$, $\rho(G_{\mathbb{Q},\{2,\infty\}})$ is a finite $2$-group, and the canonical map $\rho(G_{\mathbb{Q},\{2,\infty\}})\to\bar{\rho}(G_{\mathbb{Q},\{2,\infty\}})$ is an isomorphism. Moreover, if $\rho$ factors through $G_{\mathbb{Q},\{2\}}$, then $\rho(G_{\mathbb{Q},\{2,\infty\}})$ is cyclic of order a power of $2$, where $G_{\mathbb{Q},\{2\}}$ is the Galois group of a maximal totally real extension over $\mathbb{Q}$ unramified at all finite places $v\neq 2$ of $\mathbb{Q}$.

Furthermore, a versal deformation of $\bar{\rho}$ in the sense of \cite[Proposition 1 (b)]{Maz} is given by the strict equivalence class of the pair consisting of the ring $W(k)$ of $p$-typical Witt vectors over $k$ and the composition $G_{\mathbb{Q},\{2,\infty\}}\to\bar{\rho}(G_{\mathbb{Q},\{2,\infty\}})\to \GL_n(W(k))$, where $\bar{\rho}(G_{\mathbb{Q},\{2,\infty\}})\to \GL_n(W(k))$ is a lift of the inclusion $\bar{\rho}(G_{\mathbb{Q},\{2,\infty\}})\to \GL_n(k)$ to $W(k)$, which is uniquely determined up to strict equivalence (see \cite[1.9 (a)]{Maz}).
\end{theorem}

\begin{theorem}\label{Theorem 2}
Let $k,\bar{\rho}$ be as in Theorem \ref{Theorem 1}, and $q$ the cardinality of $k$. We assume that one of the following conditions holds.
\begin{enumerate}
\item[(a)] We have $n=2$, and $q\not\equiv \pm 1\mod{2^4}$.
\item[(b)] We have $n=2$, $q\not\equiv \pm 1\mod{2^5}$, and $\Proj(\bar{\rho})(G_{\mathbb{Q},\{2,\infty\}})\subset \PSL_2(k)$, where $\Proj(\bar{\rho}):G_{\mathbb{Q},\{2,\infty\}}\to \PGL_2(k)$ is as in Theorem \ref{Theorem 1}.
\item[(c)] We have $n=3$, and $q\equiv 3 \mod{2^3}$.
\end{enumerate}
Then, a $2$-Sylow subgroup of $\Proj(\bar{\rho})(G_{\mathbb{Q},\{2,\infty\}})$ has order less than or equal to $2^4$, and is not cyclic of order $2^4$. Consequently, Theorem \ref{Theorem 1} implies that for any lift $\rho:G_{\mathbb{Q},\{2,\infty\}}\to \GL_n(R)$ of $\bar{\rho}$ to $R$ where $R$ is a complete noetherian local ring equipped with an isomorphism $R/\mathfrak{m}\to k$, $\rho(G_{\mathbb{Q},\{2,\infty\}})$ is a finite $2$-group. Moreover, if $\rho$ factors through $G_{\mathbb{Q},\{2\}}$, then $\rho(G_{\mathbb{Q},\{2,\infty\}})$ is cyclic of order a power of $2$.

Furthermore, a versal deformation of $\bar{\rho}$ is given by the strict equivalence class of the pair consisting of $W(k)$ and the composition $G_{\mathbb{Q},\{2,\infty\}}\to\bar{\rho}(G_{\mathbb{Q},\{2,\infty\}})\to \GL_n(W(k))$ described in Theorem \ref{Theorem 1}.
\end{theorem}

\begin{theorem}\label{Theorem 3}
Let $k$ be a finite field of odd characteristic with cardinality $q$, let $F$ be a complete discrete valuation field, with respect to a non-trivial valuation, having finite residue field $k$ of odd characteristic, and $\rho:G_{\mathbb{Q},\{2,\infty\}}\to \GL_n(F)$ a continuous group homomorphism. We assume that one of the following conditions holds.
\begin{enumerate}
\item[(a)] We have $n=2$, and $q\not\equiv \pm 1\mod{2^4}$.
\item[(b)] We have $n=2$, $q\not\equiv \pm 1\mod{2^5}$, and $\Proj(\rho)(G_{\mathbb{Q},\{2,\infty\}})\subset \PSL_2(F)$, where $\Proj(\rho):G_{\mathbb{Q},\{2,\infty\}}\to \PGL_2(F)$ is the composition of $\rho$ followed by the canonical map $\GL_2(F)\to \PGL_2(F)$.
\item[(c)] We have $n=3$, and $q\equiv 3 \mod{2^3}$.
\end{enumerate}
Then, $\rho(G_{\mathbb{Q},\{2,\infty\}})$ is a finite $2$-group. Under Condition (c), $\rho$ is reducible. Furthermore, if $\rho$ factors through $G_{\mathbb{Q},\{2\}}$, then $\rho(G_{\mathbb{Q},\{2,\infty\}})$ is cyclic of order a power of $2$.
\end{theorem}

At this point, the author is not able to generalize Theorem \ref{Theorem 3} to arbitrary continuous group homomorphisms $\rho:G_{\mathbb{Q},\{2,\infty\}}\to \GL_3(\overline{\mathbb{Q}_p})$, however, a generalization could be possible, once we verify that $\rho(G_{\mathbb{Q},\{2,\infty\}})$ is finite.

\begin{proposition}\label{Proposition 1}
Let $\rho:G_{\mathbb{Q},\{2,\infty\}}\to \GL_3(\overline{\mathbb{Q}_p})$ be a continuous group homomorphism. We assume that $\rho(G_{\mathbb{Q},\{2,\infty\}})$ is finite. Then, $\rho(G_{\mathbb{Q},\{2,\infty\}})$ is a finite $2$-group, and $\rho$ is reducible. Moreover, if $\rho$ factors through $G_{\mathbb{Q},\{2\}}$, then $\rho(G_{\mathbb{Q},\{2,\infty\}})$ is finite cyclic of order a power of $2$.
\end{proposition}

One novelty of this paper is that we prove new cases of the unramified Fontaine-Mazur conjecture in dimension three using an approach, new to the author, based on results concerning the inverse Galois theory, particularly, those proved by Harbater and Jones (Lemma \ref{Lemma 1}). Consequently, our results impose no conditions on $\rho$, such as oddness, or on $\bar{\rho}$, such as geometric irreducibility.

\section*{Acknowledgement}
This work is supported by JSPS KAKENHI Grant-in-Aid for Scientific Research (C) 22K03227 and Grant-in-Aid for Scientific Research (S) 24H00015.

\section*{AI disclosure}
During the preparation of this manuscript, the author used OpenAI's ChatGPT(GPT-6) solely for language editing and improving the clarity and readability of the exposition. All mathematical content was developed and independently verified by the author without AI assistance. The author reviewed the AI-assisted edits and takes full responsibility for the content of the final manuscript.

\subsection*{Notation}

For a group $G$, let $Z(G)$ denote its center. For a commutative ring $R$ and $n\in\mathbb{Z}_{>0}$, let $\PGL_n(R)=\GL_n(R)/Z(\GL_n(R)),\PSL_n(R)=\SL_n(R)/Z(\SL_n(R))$. For a group homomorphism $\rho:G\to \GL_n(R)$, let $\Proj(\rho):G\to \PGL_n(R)$ be the composition of $\rho$ followed by the canonical map $\GL_n(R)\to \PGL_n(R)$. Furthermore, when $k$ is a finite field of characteristic $p$, $R$ is a complete noetherian local ring equipped with an isomorphism $R/\mathfrak{m}\to k$, and a group homomorphism $\bar{\rho}:G\to \GL_n(k)$, a lift of $\bar{\rho}$ to $R$ means a continuous group homomorphism $\rho:G\to\GL_n(R)$ such that $\bar{\rho}$ is equal to the composition of $\rho$ followed by the map $\GL_n(R)\to\GL_n(R/\mathfrak{m})\to \GL_n(k)$, where $\GL_n(R)\cong\varprojlim_i\GL_n(R/\mathfrak{m}^i)$ is endowed with the profinite topology.

We adopt terminology and notation in \cite{Ser;G} for profinite groups $G$. For example, let $[G:1]$ denote the order of $G$ as a profinite group, which is given by a supernatural number, that is, a product of the form $\Pi_pp^{n_p}$, where $n_p\in\mathbb{Z}_{\ge 0}\cup\{\infty\}$, and $p$ runs over the set of primes; a profinite group $G$ is called a pro-$p'$-group for a prime $p$ if $p\nmid [G:1]$. Furthermore, for a continuous group homomorphism $\varphi:G\to G'$ of profinite groups, we regard $\varphi(G)$ as a profinite group with respect to the subspace topology inherited from $G'$.

\section{Lemmas on profinite groups and the inverse Galois theory}

\begin{lemma}\label{Lemma 3}
Let $\varphi:G\to G'$ be a continuous group homomorphism of profinite groups, $p$ a prime, and $H$ a pro-$p$-Sylow subgroup of $G$. If $\varphi$ is surjective, then $\varphi(H)$ is a pro-$p$-Sylow subgroup of $G'$. Moreover, if we further assume that $\varphi$ has a pro-$p'$ kernel, then $H$ is isomorphic to a pro-$p$-Sylow subgroup of $G'$.
\end{lemma}
\begin{proof}
The first assertion is proved in \cite[Proposition 4, Chapter 1]{Ser;G}. If $\varphi$ has a pro-$p'$ kernel, then $\varphi|_H$ is injective, which implies the second assertion.
\end{proof}

\begin{lemma}\label{Lemma 1}
\begin{enumerate}
\item Let $G$ be a finite group, and $\rho:G_{\mathbb{Q},\{2,\infty\}}\to G$ a group homomorphism, and $H$ a $2$-Sylow subgroup of $\rho(G_{\mathbb{Q},\{2,\infty\}})$. We assume that $2^5\nmid [H:1]$ and that $H$ is not cyclic of order $2^4$. Then, $\rho(G_{\mathbb{Q},\{2,\infty\}})$ is a finite $2$-group of order less than or equal to $2^4$.
\item A maximal pro-$2$-quotient of $G_{\mathbb{Q},\{2\}}$ is isomorphic to $\mathbb{Z}_2$.
\end{enumerate}
\end{lemma}
\begin{proof}
Parts (i), (ii) are proved in \cite[Proposition 3.1]{Jon}, \cite[Theorem 2.11 (b)]{Har} respectively.
\end{proof}

\begin{lemma}\label{Lemma 2}
Let $G$ be a profinite group, and $\rho:G_{\mathbb{Q},\{2,\infty\}}\to G$ a continuous group homomorphism, and $H$ a pro-$2$-Sylow subgroup of $\rho(G_{\mathbb{Q},\{2,\infty\}})$. We assume that $2^5\nmid [H:1]$ and that $H$ is not cyclic of order $2^4$. Then, $\rho(G_{\mathbb{Q},\{2,\infty\}})$ is a finite $2$-group of order less than or equal to $2^4$.
\end{lemma}
\begin{proof}
Let $\{U_{\lambda}\}_{\lambda\in\Lambda}$ be the family of open normal subgroups of $G$. Let $\lambda\in\Lambda$, and $H_{\lambda}$ a $2$-Sylow subgroup of $\rho(G_{\mathbb{Q},\{2,\infty\}})U_{\lambda}/U_{\lambda}$. Then, $2^5\nmid [H_{\lambda}:1]$, and $H_{\lambda}$ is not cyclic of order $2^4$ by applying Lemma \ref{Lemma 3} to the composition $G_{\mathbb{Q},\{2,\infty\}}\to G\to G/U_{\lambda}$. It follows that for any $\lambda\in\Lambda$, $\rho(G_{\mathbb{Q},\{2,\infty\}})U_{\lambda}/U_{\lambda}$ is a finite $2$-group of order less than or equal to $2^4$ by Lemma \ref{Lemma 1}. Therefore, there exists $\lambda_0\in\Lambda$ such that $[\rho(G_{\mathbb{Q},\{2,\infty\}})U_{\lambda_0}:U_{\lambda_0}]=\max_{\lambda\in\Lambda}[\rho(G_{\mathbb{Q},\{2,\infty\}})U_{\lambda}:U_{\lambda}]$. Then, for any $\lambda\in\Lambda$ such that $U_{\lambda}\subset U_{\lambda_0}$, the canonical map $\rho(G_{\mathbb{Q},\{2,\infty\}})U_{\lambda}/U_{\lambda}\to \rho(G_{\mathbb{Q},\{2,\infty\}})U_{\lambda_0}/U_{\lambda_0}$ is bijective by the definition of $\lambda_0$. Hence, $\rho(G_{\mathbb{Q},\{2,\infty\}})\cong\varprojlim_{\lambda\in\Lambda}\rho(G_{\mathbb{Q},\{2,\infty\}})U_{\lambda}/U_{\lambda}\cong \rho(G_{\mathbb{Q},\{2,\infty\}})U_{\lambda_0}/U_{\lambda_0}$ is a finite $2$-group of order less than or equal to $2^4$.
\end{proof}

\begin{lemma}\label{Lemma 4}
Let $k$ be a finite field of odd characteristic with cardinality $q$, let $v_2:\mathbb{Q}\to\mathbb{Z}\cup\{\infty\}$ denote the $2$-adic valuation on $\mathbb{Q}$ normalized by $v_2(2)=1$, and $s:=v_2(q-(-1)^{\frac{q-1}{2}})$.
\begin{enumerate}
\item If $q\not\equiv \pm 1 \mod{2^4}$, then $2\le s\le 3$, and a $2$-Sylow subgroup of $\PGL_2(k)$ is isomorphic to the dihedral group $D_{2^{s+1}}$ of order $2^{s+1}$.
\item If $q\not\equiv \pm 1 \mod{2^5}$, then $2\le s\le 4$, and a $2$-Sylow subgroup $H_1$ of $\PSL_2(k)$ is isomorphic to the dihedral group $D_{2^s}$ of order $2^s$.
\item Let $\bar{j}:\GL_2(k)\times \GL_1(k)\to \GL_3(k);(X,Y)\mapsto X\oplus Y$. Then, $\bar{j}$ induces an isomorphism between $2$-Sylow subgroups of $\GL_2(k)\times \GL_1(k)$ and $\GL_3(k)$.
\item If $q\equiv 3 \mod{2^3}$, then a $2$-Sylow subgroup $H_2$ of $\PGL_3(k)$ is isomorphic to the semi-dihedral group $SD_{2^4}$ of order $2^4$, that is, the semi-direct product of $\mathbb{Z}/2^3\mathbb{Z}\rtimes\mathbb{Z}/2\mathbb{Z}$, where the action is given by the map $\mathbb{Z}/2\mathbb{Z}\to \mathrm{Aut}(\mathbb{Z}/2^3\mathbb{Z});1\mapsto (x\mapsto (2^2-1)x)$.
\end{enumerate}
\end{lemma}
\begin{proof}
Parts (i), (iii) are proved in \cite[Lemma 1, Theorem 1]{CF} respectively. We prove Part (ii). We obviously have $2\le s\le 4$. A $2$-Sylow subgroup $H'$ of $\SL_2(k)$ is isomorphic to $D_{2^{s+1}}$ by \cite[Lemma 1]{CF}. By $Z(\SL_2(k))=\{\pm 1\}$ and $[Z(H'):1]=[Z(D_{2^{s+1}}):1]=2$, we have $Z(H')=Z(\SL_2(k))$. Hence, $H_1\cong H'Z(\SL_2(k))/Z(\SL_2(k))\cong H'/Z(H')\cong D_{2^{s+1}}/Z(D_{2^{s+1}})\cong D_{2^s}$. We prove Part (iv). By Part (iii), $H_2$ is isomorphic to a $2$-Sylow subgroup of $\GL_2(k)\times \GL_1(k)/\bar{j}^{-1}(Z(\GL_3(k)))$ via the map induced by $\bar{j}$. Since the map $\GL_2(k)\to \GL_2(k)\times \GL_1(k);X\mapsto X\oplus 1$ induces an isomorphism $\GL_2(k)\to \GL_2(k)\times \GL_1(k)/\bar{j}^{-1}(Z(\GL_3(k)))$, and a $2$-Sylow subgroup of $\GL_2(k)$ is isomorphic to $SD_{2^4}$ by \cite[Lemma 1]{CF}, we obtain the assertion.
\end{proof}

\begin{lemma}\label{Lemma 5}
Let $G$ be an abelian profinite group, and $p$ a prime. Then, there exists a unique maximal closed pro-$p'$-subgroup $N$ of $G$.
\end{lemma}
\begin{proof}
When $G$ is finite, the existence follows from the elementary divisor theorem, and the uniqueness follows from $N=G^{p^n}=\{g^{p^n};g\in G\}$ for sufficiently large $n$. In the general case, let $\{U_{\lambda}\}_{\lambda\in\Lambda}$ be the set of open normal subgroups of $G$, and $N_{\lambda}$ the unique maximal subgroup of $G/U_{\lambda}$ which is a $p'$-group. Then, $\{N_{\lambda}\}_{\lambda\in\Lambda}$ forms an inverse system, whose transition maps are surjective. Let $N:=\varprojlim_{\lambda\in\Lambda}N_{\lambda}$. By definition, $N$ is a closed normal subgroup of $G$, which is a pro-$p'$-group. Since we have an exact sequence of profinite groups $1\to N\to G\to\varprojlim_{\lambda\in\Lambda}(G/U_{\lambda})/N_{\lambda}\to 1$, $G/N$ is a pro-$p$-group. Let $N'$ be a closed subgroup of $G$ which is a pro-$p'$-group. Since $[N'N:N]=[N':N'\cap N]|[G:N],[N':1]$, we have $[N'N:N]=1$, that is, $N'\subset N$. This implies that $N$ satisfies the condition.
\end{proof}

\begin{lemma}\label{Lemma 6}
Let $\varphi:G\to G'$ be a continuous group homomorphism of profinite groups whose kernel is contained in $Z(G)$, and let $\rho:G_{\mathbb{Q},\{2,\infty\}}\to G$ be a continuous group homomorphism. We assume that $\varphi\circ\rho (G_{\mathbb{Q},\{2,\infty\}})$ is a pro-$2$-group. Then, $\rho(G_{\mathbb{Q},\{2,\infty\}})$ is a pro-$2$-group.
\end{lemma}
\begin{proof}
Replacing $G$ and $G'$ by $\rho(G_{\mathbb{Q},\{2,\infty\}})$ and $\varphi\circ\rho(G_{\mathbb{Q},\{2,\infty\}})$ respectively, we may assume that $G'$ is a pro-$2$-group and that $\rho$ and $\varphi$ are surjective. By applying Lemma \ref{Lemma 5} to $\ker{\varphi}$, there exists a maximal closed subgroup $N$ of $\ker{\varphi}$ which is a pro-$2'$-group. Let $H$ be a pro-$2$-Sylow subgroup of $G$. Then, $N$ is a closed normal subgroup of $G$ by $\ker{\varphi}\le Z(G)$, and $[G:N]$ is a power of $2$ by $[G:N]=[G:\ker{\varphi}][\ker{\varphi}:N]=[G':1][\ker{\varphi}:N]$. Hence, $G=NH$ by $[G:NH]|[G:N],[G:H]$. Since $N\le Z(G)$, both $N$ and $H$ are contained in the normalizer of $H$ in $G$. Hence, $H$ is normal in $G$. Hence, $G$ is the direct product of $N$ and $H$. Let $f:G_{\mathbb{Q},\{2,\infty\}}\to N$ be the composition of $\rho$ followed by the projection $G\to N$. Then, $f$ is a continuous surjection by definition, and $f(G_{\mathbb{Q},\{2,\infty\}})=1$ as $G_{\mathbb{Q},\{2,\infty\}}^{\mathrm{ab}}\cong \mathbb{Z}_2^{\times}$ by the global class field theory. Hence, $N=1$. Therefore, $\rho(G_{\mathbb{Q},\{2,\infty\}})=G=H$ is a pro-$2$-group.
\end{proof}

\begin{lemma}\label{Lemma 7}
Let $n$ be either $1,2$, or $3$, and $G$ a finite subgroup of $\GL_n(\mathbb{C})$. If there exists a surjective group homomorphism $\rho:G_{\mathbb{Q},\{2,\infty\}}\to G$, then $G$ is a finite $2$-group.
\end{lemma}
\begin{proof}
Let $\psi:G\to \GL_n(\mathbb{C})$ be the inclusion. In the case of $n=1$, $G$ is a finite $2$-group since $\rho$ factors through $G_{\mathbb{Q},\{2,\infty\}}^{\mathrm{ab}}\cong\mathbb{Z}_2^{\times}$.

In the case of $n=2$, we assume that $\psi$ is reducible. Then, $\psi$ is equivalent to the direct sum of two one-dimensional representations $\chi_1,\chi_2$. By the case of $n=1$, the images of $\chi_1,\chi_2$ are finite $2$-groups. Hence, $G$ is a finite $2$-group. We assume that $\psi$ is irreducible. Then, $\Proj(\psi)(G)$ is isomorphic to either a cyclic group, a dihedral group, $A_4$, $S_4$, or $A_5$ by Klein's theorem \cite[Theorem 4.9]{BFO}. By Part (i) of Lemma \ref{Lemma 1}, the case of $A_4,S_4$, or $A_5$ does not occur. If $\Proj(\psi)(G)$ is isomorphic to a cyclic or dihedral group, $\Proj(\psi)(G)$ is of order a power of $2$ \cite[Example 2.16]{Har}. Hence, $G$ is a finite $2$-group by applying Lemma \ref{Lemma 6} to $G\to\Proj(\psi)(G)$. Thus, the case of $n=2$ is proved.

In the case of $n=3$, we assume that $\psi$ is reducible. Then, $\psi$ is equivalent to the direct sum of representations $\chi,\eta$ of dimension one, two respectively. By the cases of $n=1,2$, the images of $\chi,\eta$ are finite $2$-groups. Hence, $G$ is a finite $2$-group. We assume that $\psi$ is irreducible. We prove that this case does not occur. In this case, $\psi$ is either imprimitive or primitive. Recall that $\psi$ is called imprimitive if its image is conjugate to a subgroup of the group $M$ of monomial matrices $X$, that is, each column and row of $X$ contains a single non-zero entry; we call $\psi$ primitive if it is not imprimitive. We assume that $\psi$ is imprimitive. After replacing $\psi$ by its conjugate, we may assume $\psi(G)\subset M$. We have the isomorphism $\pi:D\rtimes S_3\to M;((a_{ij}),\sigma)\mapsto (a_{\sigma(i)\sigma(j)})$ by \cite[\S 2]{BFO}, where $D$ denotes the subgroup of $\GL_3(\mathbb{C})$ consisting of diagonal matrices. By abuse of notation, we also denote by $\psi$ the map $G\to M$. Then, the image of the composition of $\pi^{-1}\circ\psi$ followed by the projection $D\rtimes S_3\to S_3$ is a transitive subgroup $T$ of $S_3$, which is either $A_3$ or $S_3$. By applying Part (i) of Lemma \ref{Lemma 1} to the surjection $G_{\mathbb{Q},\{2,\infty\}}\to G\to M\to T$, we obtain a contradiction. We assume that $\psi$ is primitive. Then, $\Proj(\psi)(G)$ is isomorphic to $(C_3\times C_3)\rtimes H$ by \cite[Theorem 11.6]{BFO}, where $H$ is isomorphic to either $\mathbb{Z}/2^2\mathbb{Z}$, the quaternion group $Q_{2^3}$ of order $2^3$, or $\SL_2(\mathbb{F}_3)$. In any case, we obtain a contradiction by applying Part (i) of Lemma \ref{Lemma 1} to the map $G_{\mathbb{Q},\{2,\infty\}}\to \Proj(\psi)(G)\cong (C_3\times C_3)\rtimes H$. Thus, the case of $n=3$ is proved.
\end{proof}

\section{Proof of results}

\begin{proof}[{Proof of Theorem \ref{Theorem 1}}]
We prove that $\rho(G_{\mathbb{Q},\{2,\infty\}})$ is a finite $2$-group. Since the map $\GL_n(R)\to \GL_n(R/\mathfrak{m})$ has a pro-$p$ kernel, so does the map $\PGL_n(R)\to \PGL_n(R/\mathfrak{m})$, and $\GL_n(R)$ has a finite pro-$2$-Sylow subgroup. Hence, by Lemma \ref{Lemma 3}, a pro-$2$-Sylow subgroup of $\Proj(\rho)(G_{\mathbb{Q},\{2,\infty\}})$ is isomorphic to a pro-$2$-Sylow subgroup of $\Proj(\bar{\rho})(G_{\mathbb{Q},\{2,\infty\}})$. Therefore, $\Proj(\rho)(G_{\mathbb{Q},\{2,\infty\}})$ is a finite $2$-group by assumption. By applying Lemma \ref{Lemma 6} to the map $\rho(G_{\mathbb{Q},\{2,\infty\}})\to \Proj(\rho)(G_{\mathbb{Q},\{2,\infty\}})$, $\rho(G_{\mathbb{Q},\{2,\infty\}})$ is a pro-$2$-subgroup of $\GL_n(R)$. Hence, $\rho(G_{\mathbb{Q},\{2,\infty\}})$ is a finite $2$-group.

The map $\rho(G_{\mathbb{Q},\{2,\infty\}})\to\bar{\rho}(G_{\mathbb{Q},\{2,\infty\}})$ is an isomorphism since the reduction map $\GL_n(R)\to \GL_n(R/\mathfrak{m})$ has a pro-$2'$ kernel. If $\rho$ factors through $G_{\mathbb{Q},\{2\}}$, then $\rho(G_{\mathbb{Q},\{2,\infty\}})$ is cyclic of order a power of $2$ by Part (ii) of Lemma \ref{Lemma 1}.

We prove the rest of the assertion. Let $G:=G_{\mathbb{Q},\{2,\infty\}}/\ker{\bar{\rho}}$, and $\bar{\rho}':G\to \GL_n(k)$ the map induced by $\bar{\rho}$. Since $G$ is a finite $2$-group, there exists, by \cite[Exercise 15.9]{Ser;LFG}, a lift $\rho':G\to \GL_n(W(k))$ of $\bar{\rho}'$ to $W(k)$, which is unique up to strict equivalence. Let $\rho^v:G_{\mathbb{Q},\{2,\infty\}}\to \GL_n(W(k))$ be the composition of $G_{\mathbb{Q},\{2,\infty\}}\to G$ followed by $\rho'$. By the definition of the versal deformation, it suffices to prove that for any lift $\rho:G_{\mathbb{Q},\{2,\infty\}}\to \GL_n(R)$ of $\bar{\rho}$ to $R$, $i\circ \rho^v$ is strictly equivalent to $\rho$, where $i:\GL_n(W(k))\to \GL_n(R)$ is the map induced by the lift $W(k)\to R$ of the inverse to the given isomorphism $R/\mathfrak{m}\to k$. By the result proved above, $\rho$ is uniquely written as the composition of $G_{\mathbb{Q},\{2,\infty\}}\to G$ followed by a map $\rho'':G\to \GL_n(R)$. The left $W(k)[G]$-module $M:=W(k)^n$ associated to $\rho'$ is projective by \cite[Proposition 43]{Ser;LFG}. It follows that the left $R[G]$-module $M_R:=R^n$ associated to $i\circ \rho'$ is projective, since there exists an isomorphism $M_R\cong R[G]\otimes_{W(k)[G]}M$. Let $N$ be the left $R[G]$-module $R^n$ associated to $\rho''$. Then, there exists a $R[G]$-linear map $\alpha:M_R\to N$ lifting the identity map $(R/\mathfrak{m})^n\to (R/\mathfrak{m})^n$. By Nakayama's lemma, $\alpha$ is an isomorphism, which implies that $i\circ\rho'$ is strictly equivalent to $\rho''$. Thus, $i\circ \rho^v$ is strictly equivalent to $\rho$.
\end{proof}

\begin{proof}[{Proof of Theorem \ref{Theorem 2}}]
Let $s:=v_2(q-(-1)^{\frac{q-1}{2}})$, where $v_2$ is as in Lemma \ref{Lemma 4}. Under Conditions (a), (b), and (c) respectively, Parts (i), (ii), and (iv) of Lemma \ref{Lemma 4} respectively imply that a $2$-Sylow subgroup $H$ of $\Proj(\bar{\rho})(G_{\mathbb{Q},\{2,\infty\}})$ is isomorphic to a subgroup of $D_{2^{s+1}}$, $D_{2^s}$, and $SD_{2^4}$ respectively, where we have $2\le s\le 3,2\le s\le 4$ under Conditions (a), (b) respectively. Hence, $2^5\nmid [H:1]$, and $H$ is not cyclic of order $2^4$.
\end{proof}

\begin{proof}[{Proof of Theorem \ref{Theorem 3}}]
We prove that $\rho(G_{\mathbb{Q},\{2,\infty\}})$ is a finite $2$-group. By \cite[Theorem 2, Chapter 4, Appendix 1]{Ser;L}, there exists $X\in \GL_n(F)$ such that $\sigma_X\circ \rho:G_{\mathbb{Q},\{2,\infty\}}\to \GL_n(F)$ factors through $\GL_n(\mathcal{O}_F)$, where $\sigma_X:\GL_n(F)\to \GL_n(F);Y\mapsto X^{-1}YX$, and $\mathcal{O}_F$ denotes the ring of integers of $F$. After replacing $\rho$ by $\sigma_X\circ\rho$, we may assume that $\rho(G_{\mathbb{Q},\{2,\infty\}})\subset \GL_n(\mathcal{O}_F)$. By abuse of notation, we denote by $\rho$ the map $G_{\mathbb{Q},\{2,\infty\}}\to \GL_n(\mathcal{O}_F)$. Then, we obtain the assertion by applying Theorem \ref{Theorem 2} to $\rho$, after verifying that $\Proj(\bar{\rho})(G_{\mathbb{Q},\{2,\infty\}})\subset \PSL_2(k)$ under Condition (b). Here, $\bar{\rho}$ denotes the reduction of $\rho$. Since we have $\rho(G_{\mathbb{Q},\{2,\infty\}})\subset \SL_2(F)F^{\times}\cap \GL_2(\mathcal{O}_F)$ by Condition (b), we have only to prove $\SL_2(F)F^{\times}\cap \GL_2(\mathcal{O}_F)\subset \SL_2(\mathcal{O}_F)\mathcal{O}_F^{\times}$. Let $X\in \SL_2(F)F^{\times}\cap \GL_2(\mathcal{O}_F)$. We write $X=Y\alpha$ with $Y\in \SL_2(F),\alpha\in F^{\times}$. By $\det{X}=(\det{Y})\alpha^2=\alpha^2$, we have $\alpha^2\in\mathcal{O}_F^{\times}$. Hence, $\alpha\in\mathcal{O}_F^{\times}$ and $Y=\alpha^{-1}X\in \SL_2(F)\cap \GL_2(\mathcal{O}_F)=\SL_2(\mathcal{O}_F)$. Thus, $X=Y\alpha\in \SL_2(\mathcal{O}_F)\mathcal{O}_F^{\times}$.

We prove that under Condition (c), $\rho$ is not irreducible. We may assume that $\rho(G_{\mathbb{Q},\{2,\infty\}})\subset \GL_3(\mathcal{O}_F)$ as before. Let $j:\GL_2(\mathcal{O}_F)\times \GL_1(\mathcal{O}_F)\to \GL_3(\mathcal{O}_F);(X,Y)\mapsto X\oplus Y$, and $H$ a pro-$2$-Sylow subgroup of $\GL_2(\mathcal{O}_F)\times \GL_1(\mathcal{O}_F)$. Then, $j(H)$ is a finite pro-$2$-Sylow subgroup of $\GL_3(\mathcal{O}_F)$ by Lemma \ref{Lemma 3}, Part (iii) of Lemma \ref{Lemma 4}, and the fact that the maps $\GL_2(\mathcal{O}_F)\times \GL_1(\mathcal{O}_F)\to \GL_2(k)\times \GL_1(k),\GL_3(\mathcal{O}_F)\to \GL_3(k)$ have pro-$p$ kernels. Hence, $\rho(G_{\mathbb{Q},\{2,\infty\}})\subset \sigma_X(j(H)) $ for some $X\in \GL_3(\mathcal{O}_F)$, which implies the assertion.
\end{proof}

\begin{proof}[{Proof of Proposition \ref{Proposition 1}}]
We fix an embedding $\overline{\mathbb{Q}_p}\to\mathbb{C}$. Then, by applying Lemma \ref{Lemma 7} to the composition $G_{\mathbb{Q},\{2,\infty\}}\to \GL_3(\overline{\mathbb{Q}_p})\to \GL_3(\mathbb{C})$, $\rho(G_{\mathbb{Q},\{2,\infty\}})$ is a finite $2$-group. Since the dimension of any irreducible representation of a finite $2$-group over $\overline{\mathbb{Q}_p}$ is a power of $2$, the representation $G_{\mathbb{Q},\{2,\infty\}}/\ker{\rho}\to \GL_3(\overline{\mathbb{Q}_p})$ induced by $\rho$ is not irreducible. Hence, $\rho$ is not irreducible.
\end{proof}






\begin{thebibliography}{99}
\bibitem[BFO21]{BFO}
Z. B\'acskai, D.~L. Flannery and E.~A. O'Brien, Classifying finite monomial linear groups of prime degree in characteristic zero, Internat. J. Algebra Comput. {\bf 31} (2021), no.~8, 1547--1585
\bibitem[Bos99]{Bos}
N. Boston, Some cases of the Fontaine-Mazur conjecture. II, J. Number Theory {\bf 75} (1999), no.~2, 161--169
\bibitem[CF64]{CF}
R.~W. Carter and P. Fong, The Sylow $2$-subgroups of the finite classical groups, J. Algebra {\bf 1} (1964), 139--151
\bibitem[FM95]{FM}
J.-M. Fontaine and B.~C. Mazur, Geometric Galois representations, in {\it Elliptic curves, modular forms, \& Fermat's last theorem (Hong Kong, 1993)}, 41--78, Ser. Number Theory, I, Int. Press, Cambridge, MA, 1995
\bibitem[Har94]{Har}
D. Harbater, Galois groups with prescribed ramification, in {\it Arithmetic geometry (Tempe, AZ, 1993)}, 35--60, Contemp. Math., 174, Amer. Math. Soc., Providence, RI, 1994
\bibitem[Jon11]{Jon}
J.~W. Jones, Wild ramification bounds and simple group Galois extensions ramified only at 2, Proc. Amer. Math. Soc. {\bf 139} (2011), no.~3, 807--821
\bibitem[KW03]{KW}
M. Kisin and S. Wortmann, A note on Artin motives, Math. Res. Lett. {\bf 10} (2003), no.~2-3, 375--389
\bibitem[Luo26]{Luo}
Y. Luo, On Boston's Unramified Conjecture for $\mathrm{GL}_2$ and McLeman's $(3,3)$-Conjecture, arXiv:2609.37252
\bibitem[Maz89]{Maz}
B.~C. Mazur, Deforming Galois representations, in {\it Galois groups over ${\bf Q}$ (Berkeley, CA, 1987)}, 385--437, Math. Sci. Res. Inst. Publ., 16, Springer, New York, 1989
\bibitem[Ser77]{Ser;LFG}
J.-P. Serre, {\it Linear representations of finite groups}, translated from the second French edition by Leonard L. Scott, 
Graduate Texts in Mathematics, Vol. 42, Springer, New York-Heidelberg, 1977
\bibitem[Ser92]{Ser;L}
J.-P. Serre, {\it Lie algebras and Lie groups}, second edition, 
Lecture Notes in Mathematics, 1500, Springer, Berlin, 1992
\bibitem[Ser97]{Ser;G}
J.-P. Serre, {\it Galois cohomology}, translated from the French by Patrick Ion and revised by the author, 
Springer, Berlin, 1997
\end{thebibliography}
\end{document}